\documentclass[11pt]{amsart}

\usepackage[a4paper,top=2.3cm,bottom=2.3cm,left=1.7cm,right=1.7cm,marginparwidth=1.75cm]{geometry}
\usepackage[square,compress,comma,numbers,sort]{natbib}
\usepackage[colorlinks=true,citecolor=blue!55!black,linkcolor=blue!45!black,urlcolor=blue!55!black]{hyperref}
\usepackage{amsfonts,mathtools,amssymb}
\usepackage[T1]{fontenc}
\usepackage[british]{babel}
\usepackage{lmodern,microtype,xcolor}
\usepackage{amsthm}
\usepackage{cleveref}
\usepackage{bookmark}
\usepackage{aliascnt}

\crefname{section}{Section}{Sections}
\Crefname{section}{Section}{Sections}
\ifdefined\pdfglyphtounicode
  \InputIfFileExists{glyphtounicode-cmr.tex}{}{}
\fi

\newtheorem{theorem}{Theorem}[section]
\crefname{theorem}{Theorem}{Theorems}
\Crefname{theorem}{Theorem}{Theorems}

\newaliascnt{corollary}{theorem}
\newtheorem{corollary}[corollary]{Corollary}
\aliascntresetthe{corollary}
\crefname{corollary}{Corollary}{Corollaries}
\Crefname{corollary}{Corollary}{Corollaries}

\newaliascnt{lemma}{theorem}
\newtheorem{lemma}[lemma]{Lemma}
\aliascntresetthe{lemma}
\crefname{lemma}{Lemma}{Lemmas}
\Crefname{lemma}{Lemma}{Lemmas}

\allowdisplaybreaks[1]

\newcommand{\abs}[1]{\left\lvert #1 \right\rvert}

\DeclarePairedDelimiterXPP\pk[1]{\mathbb{P}}\{\}{}{#1}
\DeclarePairedDelimiterXPP\E[1]{\mathbb{E}}\{\}{}{#1}

\newcommand{\R}{\mathbb R}
\newcommand{\one}{\mathbb I}

\numberwithin{equation}{section}
\begin{document}

\title[Persistence of fBM]{Sharp persistence asymptotics\\ for fractional Brownian motion}
\author{Enkelejd Hashorva}
	\address{Enkelejd Hashorva, Department of Actuarial Science,
		University of Lausanne,
		UNIL-Dorigny, 1015 Lausanne, Switzerland
	}
	\email{Enkelejd.Hashorva@unil.ch}

\author{Svyatoslav Novikov}
	\address{Svyatoslav Novikov, Department of Actuarial Science,
		University of Lausanne,
		UNIL-Dorigny, 1015 Lausanne, Switzerland
	}
	\email{Svyatoslav.Novikov@unil.ch}
\date{\today}
\begin{abstract}
Let $B$ be a standard fractional Brownian motion with Hurst index $H\in(0,1)$.
We prove that
\[
 \pk*{\sup_{0\le t\le 1 }B(t)\le T^{-H}}
 =C_HT^{H-1}\bigl(1+O(T^{-\min(H,1-H)})\bigr),
 \qquad T\to\infty,
\]
where $C_H\in(0,\infty)$, and show further 
that the above result extends naturally to   
the persistence asymptotics of $B$ at level $1$ on
$[-\tau T^\alpha,T], 0\le\alpha\le1, \tau> 0$ with corresponding exponent $1-H+\alpha H$.  
As a by-product we express Pickands' constant in terms of the limiting
ratio of two persistence probabilities.
 \end{abstract}

\maketitle

\section{Introduction and main results}\label{intro}

Let $B(t),\,t\in\R$ be a standard fractional Brownian motion (fBM)
with Hurst index $H\in(0,1)$, continuous paths and covariance
\[
 \E*{B(s)B(t)}=\tfrac12\big(|s|^{2H}+|t|^{2H}-|t-s|^{2H}\big),
 \qquad s,t\in\R 
\]
and define the persistence probability 
\[
 p(L,T)=\pk*{\sup_{-L/T\le t\le 1}B(t)\le T^{-H}},\qquad p_T=p(0,T), \quad L\ge0,T>0.
\]
In view of \cite[Theorem~1]{Molchan}, $p_T=T^{H-1+o(1)}$
as $T\to\infty$ for all $H\in(0,1)$. Later \cite{Aurzada2011}
obtained bounds up to logarithmic factors, see also \cite{AGP,AS}.

As shown recently, a power trend gives a different asymptotic regime.
Specifically, for $H>1/2$ and fixed $\kappa>0$ the persistence assertion in
\cite[Theorem~2.8 and Remark~2.9(i)]{HashNovDebicki} yields\footnote{Take
$V=-\sqrt{2}\kappa B$ and $C=-2\kappa$ in \cite[Theorem~2.8]{HashNovDebicki}.
The strict persistence probability and the endpoint probability bound
the left-hand side of \eqref{21} from below and above, respectively.
The endpoint has a continuous distribution.}
\begin{equation}\label{21}
 \pk*{\sup_{0\le t\le T}(B(t)+\kappa t^{2H})\le1}
 \sim\pk*{B(T)+\kappa T^{2H}\le1}
 \sim\frac{e^\kappa}{\kappa\sqrt{2\pi}T^H}e^{-\kappa^2T^{2H}/2},
 \qquad T\to\infty .
\end{equation}
Here and below $\sim$ denotes asymptotic equivalence. At $\kappa=0$
the endpoint probability tends to $1/2$, whereas $p_T\to0$ as $T\to\infty$.\\ 
In the case of Brownian motion, i.e.,   $H=1/2$ we obtain 
directly from the reflection principle
\[
 p_T=\sqrt{\frac2\pi}\int_0^{1/\sqrt T}e^{-v^2/2}dv
 =\sqrt{\frac2\pi}T^{-1/2}\big(1-\tfrac1{6T}+O(T^{-2})\big),
 \qquad T\to\infty ,
\]
while a recent breakthrough result of   \cite[Theorem~B]{Monch} shows that for $H< 1/2$ 
$$p_T\sim C_HT^{H-1}$$
 with $C_H\in(0,\infty)$,  which is expressed in terms of
the expected maximum on $[0,1]$ and a tilted tangent law at the maximum.

Extending the observation interval to the left can change the persistence
exponent. Indeed, in the light of the findings  of    \cite[Theorem~3]{Molchan}  
$\ln p(T,T)\sim-\ln T$ and more generally, 
\cite[Proposition~2.15]{Molchan2012} proved that
\[
 p(T^\alpha,T)=T^{-(1-H+\alpha H)+o(1)},\qquad 0\le\alpha\le1 .
\]

Another motivating result for our investigation is due to   \cite[Proposition~3.1]{DebickiHashorva2017} which establishes  
\[
 \pk*{\sup_{k\in\mathbb Z\setminus\{0\}}B(1/k)\le T^{-H}}
 \sim 2^{1/(2H)}\mathcal H_{2H}T^{-1},\qquad T\to\infty ,
\]
where $\mathcal H_{2H}$ is Pickands' constant defined by
\[
 \mathcal H_{2H}=\lim_{L\to\infty}\frac{\mathcal H_{2H}(L)}{L},
 \qquad
 \mathcal H_{2H}(L)=\E*{\sup_{0\le t\le L}e^{\sqrt2 B(t)-t^{2H}}}.
\] 

Our main result is the following theorem.

\begin{theorem}\label{1}
Let $H\in(0,1),\,m=\min(H,1-H)$ and fix $\alpha\in[0,1]$ and $\tau\ge0$ with
$\alpha=0$ if $\tau=0$. There exists $C_H(\alpha,\tau)\in(0,\infty)$
such that
\begin{equation}\label{2}
 p(\tau T^\alpha,T)=C_H(\alpha,\tau)T^{-(1-H+\alpha H)}
 \big(1+O(T^{-mr_\alpha})\big),\qquad T\to\infty ,
\end{equation}
where $r_\alpha=\min(\alpha,1-\alpha)$ for $0<\alpha<1$ and
$r_0=r_1=1$.
For $\alpha=1$ the estimate is uniform in $\tau\ge1$.
Moreover, there exists $K_H\in(0,\infty)$ depending only on $H$ such that
\[
 C_H(\alpha,\tau)=K_H\tau^{-H},\qquad 0<\alpha<1,\quad \tau>0 .
\]
\end{theorem} 
  
If $\tau=0$, then \eqref{2} reduces to $$p_T=C_HT^{H-1}(1+O(T^{-m})),\quad C_H=C_H(0,0)$$ confirming the first-order result of \cite{Monch} for $H<1/2$, while for $\alpha=0$ and $\tau>0$, \eqref{2} reads   $$p(\tau,T)=C_H(0,\tau)T^{H-1}(1+O(T^{-m})).$$
Note further that  for $\alpha=1$ and $\tau>0$, \eqref{2} reduces to $$p(\tau T,T)=C_H(1,\tau)T^{-1}(1+O(T^{-m}))$$ sharpening the result in \cite{Molchan} for $\tau=1$; see also \cite{Molchan2000}
for the exponent when   $\alpha=1, \tau>0$.  

The implied constant in \eqref{2} may depend on $H,\alpha,\tau$ unless uniformity is stated.\\ 
For $\alpha=1$ and $0<\tau\le1$ the relative error is $O((\tau T)^{-m})$ uniformly for $\tau T\ge1$.
Further, the proof of \cref{1} implies uniformly for $1\le L\le T$
\[
 p(L,T)=K_H L^{-H}T^{H-1}
 \left(1+O\big(L^{-m}+(L/T)^m\big)\right).
\]
In both uniform estimates the implied constant depends only on $H$.
As $L\to\infty$ and $q\to\infty$, respectively, we have
\[
 C_H(0,L)=K_H L^{-H}\big(1+O(L^{-m})\big),\qquad
 C_H(1,q)=K_H q^{H-1}\big(1+O(q^{-m})\big).
\]
Since $C_H(1,\tau)=\tau^{-1}C_H(1,1/\tau)$ for $\tau>0$,
we obtain $C_H(1,\tau)=K_H\tau^{-H}(1+O(\tau^m))$ as $\tau\downarrow0$.\\

A by-product of the proof of \cref{1} is the following corollary, which expresses Pickands' constant in terms of the limiting ratio of $p_T$ and $
 Q_T=\pk{\sup_{1\le t\le T}B(t)\le0}$ and the expectation of $M_T=\sup_{0\le t\le T}B(t)$. 
\begin{corollary}\label{55}
For every $H\in(0,1)$ the limit $\ell_H=\lim_{T\to\infty}p_T/Q_T$ is finite, positive and  further 
\begin{equation}\label{58}
 \mathcal H_{2H}=2^{1-1/(2H)}H\E*{M_1}
                 \ell_H .
\end{equation}
Moreover, with $m=\min(H,1-H)$, as $T\to\infty$ we have
\[
 \frac{p_T}{Q_T}=\ell_H\big(1+O(T^{-m})\big),\qquad
 Q_T=C'_H T^{H-1}\big(1+O(T^{-m})\big),
\]
where
\[
 C'_H=\frac{2^{1-1/(2H)}H C_H}{\mathcal H_{2H}}
       \E*{M_1} .
\]
\end{corollary}

Note that in the case of Brownian motion  we have by independence $p(L,T)=p_Lp_T$ with $p_0=1$ and hence
\[
 C_{1/2}(0,L)=\sqrt{2/\pi}\,p_L,\qquad K_{1/2}=2/\pi,\qquad
 C_{1/2}(1,\tau)=(2/\pi)\tau^{-1/2}.
\]
By the reflection principle and rotational symmetry, for independent standard normal random variables $N_1,N_2$
\[
 Q_T=\pk*{N_1+\sqrt{T-1}\,|N_2|\le0}=\pi^{-1}\arcsin(T^{-1/2})
\]
implying $C'_{1/2}=1/\pi$, $\ell_{1/2}=\sqrt{2\pi}$ and further \eqref{58} giving  $\mathcal H_1=1$. 
The above expansion of $p_T$ yields a relative error of order $T^{-1}$ in \eqref{2}
for $\alpha=0,1$ and of order $T^{-\alpha}$ for $0<\alpha<1$.\\ 

Organisation of the paper: In \cref{43} we prove \cref{1} and \cref{55}. The proofs rely on a triangular coupling of Gaussian vectors conditioned to lie in lower orthants. The latter is developed in Appendix~\ref{7}.

\section{Proofs of the main results}\label{43}
For a nonempty bounded set $G\subseteq\R$ put $$M_G=\sup_{t\in G}B(t), \quad F_G(x)=\pk*{M_G\le x},   \quad  F_\varnothing(x)=1, \quad x\in\R .$$
By the Gaussian small ball property \cite{Bogachev} we have $F_G(x)>0$
for $x>0$.

On the Lamperti scale we first estimate how a change of bounds affects
the conditional means (\cref{112}). We then bound the sum of the
logarithmic derivatives over each unit interval (\cref{97}). Together
these estimates allow us to compare constraints at separated scales
conditional on those in between (\cref{115}). For finite grids $G$ of
nonzero times we show in \cref{117} that adding observations outside
$[-T,T]$ changes $\ln(F_G(x)/F_G(1))$ by at most $CT^{-m}$, uniformly
in $0<x\le1$ for $T\ge1$, which  by self-similarity yields a comparison
under dilation. Molchan's results identify the exponents.  

\subsection{Gaussian estimates on the Lamperti scale}
The Gaussian process $(V_+,V_-)$ defined by
\[
 V_\pm(s)=e^{-Hs}B(\pm e^s),\qquad s\in\R 
\]
is stationary by the self-similarity of $B$. Moreover, setting $\rho=e^{-|s|}$ we have
\begin{align}
 R(s)&=\E*{V_+(s)V_+(0)}=\E*{V_-(s)V_-(0)}
 =\tfrac12\big(\rho^H+\rho^{-H}(1-(1-\rho)^{2H})\big)>0,\label{13}\\
 R_\times(s)&=\E*{V_+(s)V_-(0)}
 =\tfrac12\big(\rho^H+\rho^{-H}(1-(1+\rho)^{2H})\big).\label{111}
\end{align}
Write $R_\pm=R\pm R_\times$ and put $a_j=|j-H|$, $j\ge0$, and
\[
 \beta_0=1,\qquad
 \beta_j=(-1)^{j+1}\binom{2H}{j},\qquad j\ge1.
\]
Expanding $(1\pm\rho)^{2H}$ in \eqref{13} and \eqref{111} yields
\[
 R_+(s)=\sum_{j=0}^\infty\beta_{2j}e^{-a_{2j}|s|},\qquad
 R_-(s)=\sum_{j=0}^\infty\beta_{2j+1}e^{-a_{2j+1}|s|}.
\]
Both series converge absolutely even at $s=0$. Indeed, the coefficients
$\beta_j$, $j\ge2$, have the same sign (and vanish for $H=1/2$), so by
monotone convergence as $\rho\uparrow1$ we obtain
\[
 \sum_{j\ge2}|\beta_j|=\lim_{\rho\uparrow1}
 \abs{1-(1-\rho)^{2H}-2H\rho}=|1-2H|.
\]
Since $2j-2H>0$ for $j\ge1$, the function
\[
 e^{H|s|}R_+(s)=1+\sum_{j=1}^\infty\beta_{2j}e^{-(2j-2H)|s|}
\]
is monotone in $|s|$ and lies between $R_+(0)=2-2^{2H-1}>0$ and $1$.
 
Given  distinct nonzero times
$t_i=\sigma_i e^{s_i}$, $\sigma_i\in\{-1,1\}$, $1\le i\le n$ we shall set below 
\[
 Z_i=V_{\sigma_i}(s_i)=|t_i|^{-H}B(t_i),\qquad
 Z=(Z_1,\ldots,Z_n)^\top ,
\]
where $V_1=V_+$ and $V_{-1}=V_-$. For either sign of $t_i$ we have (set $Y_s=V_+(s)+V_-(s)$)
\begin{equation}\label{132}
 \E*{Y_sZ_i}=R_+(s_i-s)>0,\qquad s\in\R .
\end{equation}

Let $\Sigma$ be the covariance matrix of $Z$, which   is
nonsingular. Indeed, if $\sum_{i=1}^n c_i B(t_i)=0$
almost surely, taking the covariance with $B(u)$ yields
\[
 \sum_{i=1}^n c_i\big(|t_i|^{2H}+|u|^{2H}-|t_i-u|^{2H}\big)=0,
 \qquad u\in\R .
\]
Near $t_k$ all terms except $-c_k|t_k-u|^{2H}$ are smooth.
Since $|t_k-u|^{2H}$ is not twice differentiable at $t_k$,
we have $c_k=0$ for every $k$.

We use the notation of Appendix~\ref{7}, namely given a vector $v\in(-\infty,\infty]^n$ we define
\[
 \mathcal I(v)=\{i:v_i<\infty\},\qquad
 \mathcal L(v)=\ln\pk*{Z\le v},\qquad \mu(v)=\E*{Z\mid Z\le v},
\]
write $\Lambda_i(v)=\partial_{v_i}\mathcal L(v)$ for $i\in\mathcal I(v)$
and $\Lambda_i(v)=0$ otherwise. Given a diagonal matrix $A$ we put
\[
q_A(x)=x^\top A\Sigma^{-1}x,\qquad x\in\R^n.
\]
Inequalities between vectors are understood coordinatewise.
For $I\subseteq\{1,\ldots,n\}$ let $\one_I$ be its indicator vector
and let $e_k=\one_{\{k\}}$. Hereafter   $c,C$ denote
positive constants depending only on $H$, which may change from one
occurrence to the next.\\  
As shown below in Appendix~\ref{7}, $\mathcal L$ is
concave on $\R^n$ and $\Lambda(v)\ge0$.\\ 
 The estimates in \cref{112,97,115} are uniform over all finite grids.
Adjoining an observation with threshold $+\infty$ leaves the conditioning
event and the derivatives with respect to the original bounds unchanged.

\begin{lemma}\label{112}
For every $\lambda>0$ the diagonal matrix $\Omega$ with
$\Omega_{ii}=\lambda|t_i|^{2m}$ satisfies $q_\Omega\ge0$.
If $u,v\in(-\infty,\infty]^n$, $u\ge v$ and $\mathcal I(u)=\mathcal I(v)=I$,
then for every $1\le k\le n$ we have
\begin{equation}\label{16}
 \abs{\mu_k(u)-\mu_k(v)}^2
 \le8\sum_{i\in I} e^{-2m|s_i-s_k|}(u_i-v_i)\Lambda_i(v).
\end{equation} 
\end{lemma}

\begin{proof}
We show first that both functions
\[
 s\longmapsto (R(s)\pm R_\times(s))\cosh(ms)
\]
are positive definite.
Recall that $\sum_{j\ge0}\beta_j z^j=2-(1-z)^{2H}$ for $|z|<1$,
with $a_0=H$ and $a_j=j-H$ for $j\ge1$.
Differentiating the binomial series implies 
\[
 \frac{1}{1-z^2}\sum_{j=0}^\infty a_j\beta_j z^j
 =\frac{H(1+z)(1-z)^{2H-1}}{1-z^2}
 =H(1-z)^{2H-2}, \quad  |z|<1.
\]
Comparing the coefficients of $z^k$ we obtain for all $k\ge0$
\[
 S_k=\sum_{\substack{0\le j\le k\\ j\equiv k\pmod 2}}
 a_j\beta_j
 =H(-1)^k\binom{2H-2}{k}>0.
\]

In the expansions of $R_\pm$, multiplication by $\cosh(ms)$
replaces each rate $a_j$ by $a_j-m$ and $a_j+m$, each with
coefficient $\beta_j/2$. Since $a_j\ge m$, for $H\le1/2$
the assertion follows immediately from $\beta_j\ge0$.

For $H>1/2$ we have $m=1-H$ and
\[
 \begin{aligned}
 a_j+m&\le1,\qquad \beta_j>0,\quad j=0,1,\\
 a_j-m&\ge1,\qquad \beta_j<0,\quad j\ge2.
 \end{aligned}
\]
Fix either parity and truncate the resulting expansion at
$j=k$ of that parity. Write its nonconstant part as
$f_k(s)=\sum_\ell b_\ell e^{-\lambda_\ell|s|}$,
where $\lambda_\ell>0$. By the above inequalities, for every
$\xi\in\R$ its Fourier transform satisfies
\[
 \widehat f_k(\xi)
 =2\sum_\ell\frac{\lambda_\ell b_\ell}{\lambda_\ell^2+\xi^2}
 \ge\frac{2}{1+\xi^2}\sum_\ell\lambda_\ell b_\ell
 =\frac{2S_k}{1+\xi^2}>0.
\]
Hence $f_k$ is positive definite by Fourier inversion.
Adding the nonnegative constant term and letting $k\to\infty$
proves positive definiteness of both functions.

With $\mathsf M_\pm=(R_\pm(s_i-s_j)\cosh(m(s_i-s_j)))_{i,j=1}^n$ and
$\mathsf S=\operatorname{diag}(\sigma_1,\ldots,\sigma_n)$ we obtain
\[
 2\big(\Sigma_{ij}\cosh(m(s_i-s_j))\big)_{i,j=1}^n
 =\mathsf M_++\mathsf S\mathsf M_-\mathsf S  
\]
and thus  the matrix on the left is nonnegative definite.

For $\Omega$ as in the statement we have $\Omega_{ii}=\lambda e^{2ms_i}$.
For arbitrary $x\in\R^n$ set $z=\Sigma^{-1}x$ and
$y_i=\sqrt{\Omega_{ii}}z_i$, $1\le i\le n$.
Symmetrising the quadratic form we obtain
\begin{align*}
 x^\top \Omega\Sigma^{-1}x
 &=z^\top\Sigma \Omega z=\sum_{i=1}^n\sum_{j=1}^n z_i z_j\Sigma_{ij}
                     \frac{\Omega_{ii}+\Omega_{jj}}2 =\sum_{i=1}^n\sum_{j=1}^n y_i y_j \Sigma_{ij}
                  \cosh(m(s_i-s_j))\ge0 
\end{align*}
implying  $q_\Omega\ge0$ and also $q_{\Omega^{-1}}(x)=q_\Omega(\Omega^{-1}x)\ge0$.
Next, we fix $k$,   take $\lambda=e^{-2ms_k}$ and put
\[
 A^{(k)}=\big(I_n+\tfrac12(\Omega+\Omega^{-1})\big)^{-1},
 \qquad \widetilde x=A^{(k)}x .
\]
Since $(A^{(k)})_{kk}=1/2$ and $\Sigma_{kk}=1$, we obtain
\begin{equation}\label{15}
\begin{aligned}
 q_{A^{(k)}}(x)
 &=\widetilde x^\top\Sigma^{-1}\widetilde x+
    \tfrac12\big(q_\Omega(\widetilde x)+q_{\Omega^{-1}}(\widetilde x)\big) \ge\widetilde x^\top\Sigma^{-1}\widetilde x
 \ge\abs{(\Sigma^{1/2}e_k)^\top\Sigma^{-1/2}\widetilde x}^2
 =\tfrac14|x_k|^2 .
\end{aligned}
\end{equation}
The second inequality follows by Cauchy--Schwarz.
Taking $x=\mu(u)-\mu(v)$ in \eqref{15} and applying \eqref{91}
of \cref{89}
with $A=A^{(k)}$ yields \eqref{16}, since $u\ge v$,
$\Lambda(u)\ge0$ and
\[
 (A^{(k)})_{ii}=\frac{1}{1+\cosh(2m(s_i-s_k))}\le 2e^{-2m|s_i-s_k|},
 \qquad 1\le i\le n .
\]
\end{proof}

\begin{lemma}\label{97}
Let $v\in\R^n$, $v\ge0$, and let $J$ be an interval of length one.
If   $s_i\in J$ and $v_i\ge d$ for all $i\in I$, where
$I\subseteq\{1,\ldots,n\}$ and $d\ge0$, then we have  
\begin{equation}\label{98}
 0\le\sum_{i\in I}\Lambda_i(v)\le C e^{-cd^2}.
\end{equation}
\end{lemma}

\begin{proof}  In  view of  \eqref{132} and identity \eqref{133} in Appendix~\ref{7} we have (set below $\mathcal A=\{Z\le v\}$)
\[
 -\E*{Y_s\mid\mathcal A}
 =\sum_{i=1}^n R_+(s_i-s)\Lambda_i(v).
\]
Further, the Cauchy--Schwarz inequality yields  
\[
 \mathcal M(v)=\sup_{\sigma=\pm1, s\in\R}\abs{\E*{V_\sigma(s)\mid\mathcal A}}
 \le\pk*{\mathcal A}^{-1/2}<\infty 
\]
and since $\Lambda(v)\ge0$ and $\min_{|u|\le1}R_+(u)>0$ we conclude that
\begin{equation}\label{128}
 \sum_{\substack{1\le i\le n\\ |s_i-s|\le1}}\Lambda_i(v)
 \le\frac{2\mathcal M(v)}{\min_{|u|\le1}R_+(u)},\qquad s\in\R .
\end{equation}
We derive next a uniform bound for $\mathcal M(v)$ fixing  $\sigma\in\{-1,1\}$ and $s\in\R$. Given  $b_0>0$ we set 
$u_i=v_i+b_0+|s_i-s|$, $1\le i\le n$. For each integer $j\ge0$ the indices with
$j\le|s_i-s|<j+1$ have $s_i$ in one of the two intervals
\[
 [s-j-1,s-j],\qquad [s+j,s+j+1].
\]
On these indices $u_i\ge b_0+j$. For any interval $J$ of length one put
$W_J=\max_{\sigma=\pm1}\sup_{s\in J}|V_\sigma(s)|$.
By stationarity and Fernique's theorem \cite{Bogachev} there exists
$\varepsilon>0$ depending only on $H$ such that
$\E*{\exp(2\varepsilon W_J^2)}\le C$ and thus by the union bound we
can choose $b_0$ depending only on $H$ such that
\[
 \pk*{Z\le u}\ge1-C\sum_{j=0}^\infty e^{-c(b_0+j)^2}\ge\tfrac12 .
\]

Applying \eqref{16} to $V_\sigma(s)$, adjoining $\sigma e^s$
with threshold $+\infty$ if necessary, and using \eqref{128}
on both intervals for every $j$ yields 
\begin{align*}
 &\abs{\E*{V_\sigma(s)\mid Z\le v}-\E*{V_\sigma(s)\mid Z\le u}}^2 \le8\sum_{i=1}^n e^{-2m|s_i-s|}(b_0+|s_i-s|)\Lambda_i(v)\\
 &\qquad\le C\mathcal M(v)\sum_{j=0}^\infty(b_0+j+1)e^{-2mj}
 \le C\mathcal M(v).
\end{align*} 
Using that  $\abs{\E*{V_\sigma(s)\mid Z\le u}}\le\sqrt2$, taking the
supremum over $\sigma$ and $s$ yields $\mathcal M(v)\le\sqrt2+C\sqrt{\mathcal M(v)}$ and 
consequently $\mathcal M(v)\le C$ uniformly in the grid and $v\ge0$.

Suppose next that $I\ne\varnothing$. The conditional law of $Z$
given $\mathcal A$ has log-concave density
$\one_{\{z\le v\}}/\pk*{\mathcal A}$ with respect to the law of $Z$.
Applying \cite[Theorem~1.1]{Harge} to the convex function
$z\mapsto\exp(\varepsilon\max_{i\in I}|z_i+\mu_i(v)|^2)$ yields
\[
 \E*{\exp\big(\varepsilon\max_{i\in I}|Z_i|^2\big)\mid\mathcal A}
 \le\E*{\exp\big(\varepsilon\max_{i\in I}|Z_i+\mu_i(v)|^2\big)}
 \le e^{2\varepsilon\mathcal M(v)^2}
     \E*{\exp(2\varepsilon W_J^2)}\le C
\]
and hence by Markov's inequality  
\begin{equation}\label{99}
 \pk*{\max_{i\in I}Z_i>z\mid\mathcal A}\le C e^{-cz^2},\qquad z\ge0 .
\end{equation}

On $\mathcal A$, if $Z\le v-\one_I$ fails, then $Z_i>d-1$ for
some $i\in I$ and therefore by \eqref{127} and \eqref{99} for all sufficiently
large $d$ we  obtain
\[
 0\le\sum_{i\in I}\Lambda_i(v)
 \le-\ln\pk*{Z\le v-\one_I\mid\mathcal A}
 \le-\ln\big(1-C e^{-c(d-1)^2}\big)\le C' e^{-c'd^2}.
\]
For bounded $d$, \eqref{128} and $\mathcal M(v)\le C$ complete the proof of \eqref{98}.
\end{proof}

We next estimate the effect of removing the constraints near zero
on the conditional probability of the distant constraints.

\begin{lemma}\label{115}
Given $v,\boldsymbol e,\boldsymbol f\in\R^n$ and 
$\Lambda_i^*=\sum_{\delta,\epsilon=0}^1
\Lambda_i(v+\delta\boldsymbol e+\epsilon\boldsymbol f)$ we have 
\begin{equation}\label{102}
\begin{aligned}
 &\abs{\mathcal L(v+\boldsymbol e+\boldsymbol f)+\mathcal L(v)
         -\mathcal L(v+\boldsymbol e)-\mathcal L(v+\boldsymbol f)} \le 2\left(\sum_{i=1}^n |t_i|^{2m}|\boldsymbol e_i|\Lambda_i^*\right)^{1/2}
              \left(\sum_{i=1}^n |t_i|^{-2m}|\boldsymbol f_i|\Lambda_i^*\right)^{1/2}.
\end{aligned}
\end{equation}
Let $0<r\le T$ and let $E_0,E_1$ be sets of indices such that
$|t_i|\le r$ for $i\in E_0$ and $|t_i|>T$ for $i\in E_1$.
For $j,k\ge0$ and $z\in\R^n$ with $z\ge j\one_{E_0}+k\one_{E_1}$ we have
\begin{equation}\label{131}
 \sum_{i\in E_0}|t_i|^{2m}\Lambda_i(z)\le Cr^{2m}e^{-cj^2},\qquad
 \sum_{i\in E_1}|t_i|^{-2m}\Lambda_i(z)\le CT^{-2m}e^{-ck^2}.
\end{equation}
If $v\ge0$, then
\begin{equation}\label{103}
 \abs{\ln\frac{\pk*{\mathcal B_1\mid\mathcal B\cap\mathcal B_0}}
                   {\pk*{\mathcal B_1\mid\mathcal B}}}
 \le C(r/T)^m ,
\end{equation}
where   $\mathcal B_\ell=\{Z_i\le v_i,\ i\in E_\ell\}$,
$\ell=0,1$, and $\mathcal B=\{Z_i\le v_i,\ i\notin E_0\cup E_1\}$.

\end{lemma}

\begin{proof}
Denote by $\Delta$ the mixed difference in \eqref{102} before
taking absolute values. Replacing $(v,\boldsymbol f)$ by
$(v+\boldsymbol f,-\boldsymbol f)$ changes the sign of $\Delta$
and leaves the right-hand side of \eqref{102} unchanged.
Hence we may assume that $\Delta\ge0$.

For $\lambda>0$ let $\Omega$ be diagonal with
$\Omega_{ii}=\lambda|t_i|^{2m}$ and put
\[
 \boldsymbol h=(I_n+\Omega)^{-1}
                (\boldsymbol f-\Omega\boldsymbol e).
\]
By \cref{112} we have $q_\Omega\ge0$. Applying \eqref{65}
of \cref{89}
with $A=\Omega$ to $(v,v+\boldsymbol e+\boldsymbol f)$
and then \eqref{127} yields
\begin{align*}
 \Delta
 &\le\mathcal L(v+\boldsymbol e+\boldsymbol h)
     +\mathcal L(v+\boldsymbol f-\boldsymbol h)
     -\mathcal L(v+\boldsymbol e)-\mathcal L(v+\boldsymbol f)\\
 &\le\boldsymbol h^\top
     \big(\Lambda(v+\boldsymbol e)-\Lambda(v+\boldsymbol f)\big) \le\sum_{i=1}^n|\boldsymbol h_i|\Lambda_i^* \le\lambda\sum_{i=1}^n |t_i|^{2m}|\boldsymbol e_i|\Lambda_i^*
    +\lambda^{-1}\sum_{i=1}^n |t_i|^{-2m}|\boldsymbol f_i|\Lambda_i^* .
\end{align*}
Taking the infimum over $\lambda>0$ establishes \eqref{102}.

In order to prove \eqref{131} we group the $s_i$ for $i\in E_0$ and $i\in E_1$,
respectively, in the intervals
\[
 (\ln r-\ell-1,\ln r-\ell],\qquad
 (\ln T+\ell,\ln T+\ell+1],\qquad \ell=0,1,\ldots .
\]
Apply \eqref{98} on each interval and sum the geometric series
with ratio $e^{-2m}$.

In order to prove \eqref{103}, we  take $\boldsymbol e=\one_{E_0}$, $\boldsymbol f=\one_{E_1}$ and replace $v$ in
\eqref{102} by $v+j\boldsymbol e+k\boldsymbol f$, $j,k=0,1,\ldots$.
In view of \eqref{131} the two sums under the square roots are bounded by
$Cr^{2m}e^{-cj^2}$ and $CT^{-2m}e^{-ck^2}$, respectively. Hence the
absolute value of the mixed difference is at most
$C(r/T)^m e^{-c'(j^2+k^2)}$.
Summing the mixed differences over $0\le j,k<N$ yields by telescoping
\[
 \abs{\mathcal L(v+N\boldsymbol e+N\boldsymbol f)+\mathcal L(v)
       -\mathcal L(v+N\boldsymbol e)-\mathcal L(v+N\boldsymbol f)}
 \le C(r/T)^m .
\]
Letting $N\to\infty$ removes the constraints indexed by $E_0$,
$E_1$ or their union in the corresponding terms, giving \eqref{103}.
\end{proof}

\begin{lemma}\label{117}
Let $D\subseteq D'=\{t_1,\ldots,t_n\}\subseteq\R\setminus\{0\}$ and suppose
that $|t|>T$ for all $t\in D'\setminus D$, where $T\ge1$.
If $|t_i|\ge1$ for all $i$, then for $v\in\R^n$, $v\ge0$ and $z\ge0$ we have (set $\boldsymbol d=(|t_1|^{-H},\ldots,|t_n|^{-H})^\top$)
\begin{equation}\label{135}
 \abs{J(v+z\boldsymbol d)-J(v)}\le C(z+\sqrt z)T^{-m}, \quad 
 J(v)=\mathcal L(v)-\ln\pk*{Z_i\le v_i,\ t_i\in D}
\end{equation}
and for arbitrary nonzero times as above  
\begin{equation}\label{118}
 \abs{\ln\frac{F_{D'}(x)F_D(1)}{F_D(x)F_{D'}(1)}}\le CT^{-m},
 \qquad 0<x\le1 .
\end{equation}
\end{lemma}

\begin{proof}
We may assume that $D'\setminus D\ne\varnothing$.
Put $E_1=\{i:t_i\notin D\}$, $\boldsymbol e=\one_{E_1}$ and for $j=0,1,\ldots$ set
\[
 G_j(w)=\mathcal L(w+j\boldsymbol e)-\mathcal L(w+(j+1)\boldsymbol e).
\]
Letting the bounds on $E_1$ tend to infinity yields by telescoping
$J(w)=\sum_{j=0}^\infty G_j(w)$.

Suppose first that $|t_i|\ge1$ for all $i$. With $Y_0=B(1)+B(-1)$ put
$\boldsymbol c_i=\E*{Y_0Z_i}$, $1\le i\le n$, and
$\boldsymbol h=\boldsymbol d-\boldsymbol c$. By \eqref{132} and the
absolutely convergent expansion of $R_+$ we have
\[
 \boldsymbol c_i=R_+(s_i)>0,\qquad
 \boldsymbol h_i=-\sum_{k=1}^\infty\beta_{2k}|t_i|^{H-2k},\qquad
 |\boldsymbol h_i|\le C|t_i|^{H-2}.
\] In view of
\eqref{133} we obtain   for  all  $s\ge0$ 
\[
 \frac{d}{ds}G_j(v+s\boldsymbol c)
 =\E*{Y_0\mid Z\le u+\boldsymbol e}-\E*{Y_0\mid Z\le u}, \quad u=v+s\boldsymbol c+j\boldsymbol e.
\]
Applying \eqref{16} at $1$ and $-1$, adjoining either time with
threshold $+\infty$ if necessary, and then \eqref{131} on the
original grid with $u\ge j\boldsymbol e$ yields
\[
 \abs{\frac{d}{ds}G_j(v+s\boldsymbol c)}^2
 \le C\sum_{i\in E_1}|t_i|^{-2m}\Lambda_i(u)
 \le CT^{-2m}e^{-cj^2}
\]
hence integrating over $[0,z]$ we obtain
$\abs{G_j(v+z\boldsymbol c)-G_j(v)}\le CzT^{-m}e^{-cj^2}$.

Next, we apply \eqref{102} at $w=v+z\boldsymbol c+j\boldsymbol e$
with increments $z\boldsymbol h$ and $\boldsymbol e$. All four
arguments in $\Lambda_i^*$ are bounded below by $j\boldsymbol e$,
since $\boldsymbol c,\boldsymbol d\ge0$. Grouping the $s_i$ in
$[k,k+1)$, $k=0,1,\ldots$, and applying \eqref{98} and \eqref{131}
we obtain (recall that $m\le1-H$)
\[
 \sum_{i=1}^n |t_i|^{2m}|\boldsymbol h_i|\Lambda_i^*
 \le C\sum_{k=0}^\infty e^{(2m+H-2)k}\le C,\qquad
 \sum_{i\in E_1}|t_i|^{-2m}\Lambda_i^*\le CT^{-2m}e^{-cj^2}
\] 
implying   
$\abs{G_j(v+z\boldsymbol d)-G_j(v+z\boldsymbol c)}
\le C\sqrt z T^{-m}e^{-cj^2}$ and thus 
summing both bounds over $j\ge0$ proves \eqref{135}.

Finally, $J(a\boldsymbol d)=\ln(F_{D'}(a)/F_D(a))$ for $a>0$. Next, given $a\in\{x,1\}$ we apply \eqref{103} with $r=1$, bounds
$a\boldsymbol d$ and $E_0=\{i:|t_i|<1\}$. Note that deleting these times
from both grids changes $J(a\boldsymbol d)$ by at most $CT^{-m}$.
Now applying \eqref{135} on the remaining grid with $v=x\boldsymbol d$
and $z=1-x$ establishes  \eqref{118}.
\end{proof}

\begin{proof}[Proof of \cref{1}] 
For $G=[0,1]$ or $G=[-1,q]$ with $q\ge1$, put
$p_G(T)=F_{TG}(1)$, where $TG=\{Tt:t\in G\}$.\\
We fix  next $S\ge T\ge2$ and  take increasing finite grids
$D'_n\subseteq SG\setminus\{0\}$ and set $D_n=D'_n\cap TG$,
choosing the grids so that $\bigcup_n D'_n$ and $\bigcup_n D_n$
are dense in $SG$ and $TG$, respectively.
Every point of $D'_n\setminus D_n$ has absolute value greater than $T$.
For $b\ge1$ apply \cref{117} with $x=b^{-H}$. By self-similarity
$F_{D'_n}(b^{-H})=F_{bD'_n}(1)$ and similarly for $D_n$.
Letting $n\to\infty$, we obtain by path continuity and positivity
of the limiting probabilities
\begin{equation}\label{123}
 \abs{\ln\frac{p_G(bS)p_G(T)}{p_G(S)p_G(bT)}}\le CT^{-m},
 \qquad S\ge T\ge2,\quad b\ge1 .
\end{equation}
The constant is independent of $b$ and $q$.
Since \cref{117} only requires $T\ge1$, the same bound holds for $S\ge T\ge1$.

By Molchan's logarithmic asymptotics \cite[Theorems~1 and~3]{Molchan}
for each fixed $G$ we have
\begin{equation}\label{130}
 p_G(T)=T^{-\theta_G+o(1)},\qquad
 \theta_{[0,1]}=1-H,\qquad \theta_{[-1,q]}=1,\quad q\ge1 .
\end{equation}
Indeed, for fixed $q\ge1$ the two-sided case follows from
$$p(qT,qT)\le p(T,qT)\le p(T,T),$$
while strict and non-strict inequalities
give the same exponent, since by self-similarity
\[
 \pk*{M_{TG}<1}\le p_G(T)\le\pk*{M_{TG}<2}
 =\pk*{M_{2^{-1/H}TG}<1}.
\]

For $b>1$ take $S=b^jT$ in \eqref{123} and average over
$j=0,\ldots,n-1$. By telescoping we obtain
\[
 \abs{\frac1n\ln\frac{p_G(b^nT)}{p_G(T)}
       -\ln\frac{p_G(bT)}{p_G(T)}}\le CT^{-m}.
\]
For fixed $G$, $b$ and $T$ the first term inside the absolute value
tends to $-\theta_G\ln b$ by \eqref{130}. Letting $n\to\infty$ and
setting $U=bT$ yields
\[
 \abs{\ln\frac{U^{\theta_G}p_G(U)}{T^{\theta_G}p_G(T)}}
 \le CT^{-m},\qquad U>T\ge1 .
\]
The constant in \eqref{123} is independent of $q$, so this last
bound holds uniformly in $q\ge1$. By the Cauchy criterion,
$\ln(T^{\theta_G}p_G(T))$ has a finite limit $\ln c_G$, say.
Letting $U\to\infty$ and then exponentiating, we obtain
\begin{equation}\label{124}
 \abs{\ln\frac{T^{\theta_G}p_G(T)}{c_G}}\le CT^{-m},\qquad
 p_G(T)=c_G T^{-\theta_G}\big(1+O(T^{-m})\big),
\end{equation}
where $0<c_G<\infty$ and both estimates are uniform in $q\ge1$.

Taking $C_H(0,0)=c_{[0,1]}$ proves \eqref{2} for $\alpha=\tau=0$.
By symmetry and \eqref{124}, with $C_H(1,q)=c_{[-1,q]}$ we have
\[
 T p(qT,T)=T p(T,qT)=C_H(1,q)\big(1+O(T^{-m})\big)
\]
uniformly in $q\ge1$.
For $0<\tau<1$ take $q=1/\tau$ and replace $T$ by $\tau T$.
This proves \eqref{2} for $\alpha=1$ with
$C_H(1,\tau)=\tau^{-1}C_H(1,1/\tau)$.
The relative error after this substitution is $O((\tau T)^{-m})$, uniformly for $0<\tau\le1$ and $\tau T\ge1$.

Next, for $T'\ge T\ge L>0$ take increasing finite grids of nonzero times
in $[-L,T']$ containing $T$, with dense union in each of $[-L,0)$,
$(0,T]$ and $(T,T']$. We shall apply \eqref{103} with $v_i=|t_i|^{-H}$,
$r=L$ and $E_0,E_1$ the sets of indices of times in $[-L,0)$ and
$(T,T']$, respectively. Passing to the limit as above implies 
\begin{equation}\label{100}
 \abs{\ln\frac{p(L,T')p_T}{p(L,T)p_{T'}}}
 \le C(L/T)^m,\qquad T'\ge T\ge L>0 .
\end{equation}
 Now \eqref{100} and the logarithmic bound in
\eqref{124} for $G=[0,1]$ imply by the Cauchy criterion that
$C_H(0,L):=\lim_{T\to\infty}T^{1-H}p(L,T)\in(0,\infty)$ for $L>0$ with
\[
 \abs{\ln\frac{T^{1-H}p(L,T)}{C_H(0,L)}}
 \le C\big(T^{-m}+(L/T)^m\big),\qquad T\ge\max(2,L).
\]
This proves \eqref{2} for $\alpha=0$. Taking $T=qL$ and using the
logarithmic bound in \eqref{124} for $G=[-1,q]$ yields
\[
 \abs{\ln\frac{L^H C_H(0,L)}{q^{1-H}C_H(1,q)}}
 \le C(L^{-m}+q^{-m}),\qquad L\ge2,\quad q\ge1 .
\]
Comparing two values $L'\ge L\ge2$ and letting $q\to\infty$ shows
that $\ln(L^H C_H(0,L))$ is Cauchy at infinity with error $O(L^{-m})$ and hence  for some $K_H\in(0,\infty)$
$$  L^H C_H(0,L)=K_H(1+O(L^{-m})).$$
Letting $L\to\infty$ in the preceding logarithmic bound for fixed $q\ge1$ yields
$\abs{\ln(K_H/(q^{1-H}C_H(1,q)))}\le Cq^{-m}$.
Substitution into the bound for $T^{1-H}p(L,T)$ implies  uniformly
for $2\le L\le T$
\[
 p(L,T)=K_H L^{-H}T^{H-1}
 \left(1+O\big(L^{-m}+(L/T)^m\big)\right).
\]
In view of \eqref{123} for $T\ge1$, the same argument applies for $1\le L\le T$.
Taking $L=\tau T^\alpha$ with $0<\alpha<1$ and $\tau>0$ proves
\eqref{2} with $C_H(\alpha,\tau)=K_H\tau^{-H}$.
\end{proof}
 
\begin{proof}[Proof of \cref{55}]
Define next for  $a,z\ge0$, $1\le S\le\infty$ and finite $b\in[-1,S]$  
\[
 P^a_{b,S}(z)=\pk*{B(t)\le z+a|t|^{2H},\ b\le t\le S},\qquad
 \Delta^a_S(z)=P^a_{0,S}(z)-P^a_{-1,S}(z).
\]
In our notation $M_1=M_{[0,1]}$ and note that $Q_T=P^0_{1,T}(0)$ for $T\ge1$.
Since  
$\{t^{2H}B(1/t),\,t>0\}$ has the same law as $\{B(t),\,t>0\}$ for $a=T^{-H}$ we have
\begin{equation}\label{81}
 P^a_{1,\infty}(0)=\pk*{M_1\le a}=p_T .
\end{equation}

Given $z>0$ and $b\in\{-1,0\}$ for $1\le R\le S<\infty$ we have, with $C$ independent of $a\ge0$,
\begin{equation}\label{75}
 \abs{\ln\rho^a_{b,S}(z)-\ln\rho^a_{b,R}(z)}
 \le C(1+z)R^{-m},\qquad
 \rho^a_{b,S}(z):=\frac{P^a_{b,S}(z)}{P^a_{1,S}(0)} .
\end{equation}
We first restrict the probabilities in \eqref{75} to a finite grid of
nonzero times in $[b,S]$ containing $1$ and $R$, keeping the same
notation. Deleting the observations in $[b,1)$ changes
$\ln(P^a_{b,S}(z)/P^a_{b,R}(z))$
by at most $CR^{-m}$ in view of \eqref{103}. On the remaining grid
$D'\subseteq[1,S]$ take $D=D'\cap[1,R]$ and $v_i=at_i^H$.
Applying \eqref{135} with $R$ in place of $T$, we obtain
\[
 \abs{\ln\frac{P^a_{1,S}(z)P^a_{1,R}(0)}{P^a_{1,R}(z)P^a_{1,S}(0)}}
 =\abs{J(v+z\boldsymbol d)-J(v)}
 \le C(z+\sqrt z)R^{-m}.
\]
Since $\sqrt z\le (1+z)/2$, this proves \eqref{75} on finite grids.
Taking $R=1$ yields
$$P^a_{b,S}(z)\le Ce^{Cz}P^a_{1,S}(0)$$ since $P^a_{1,1}(0)\ge1/2$.
This bound passes to dense grids and extends to $z=0$ by continuity
from above. In particular, $0<p_S\le C Q_S$ by taking $a=b=0$ and
$z=1$ implying  $P^a_{1,S}(0)\ge P^0_{1,S}(0)=Q_S>0$ for every $a\ge0$.
Also $P^a_{b,S}(z)>0$ for $z>0$ by the Gaussian small ball property and therefore  \eqref{75} also passes to the limit. With the same
choice of $a,b,z$ we obtain
\[
 \abs{\ln\frac{p_S}{Q_S}-\ln\frac{p_R}{Q_R}}\le CR^{-m},
 \qquad S\ge R\ge1 .
\]
By the Cauchy criterion $\ln(p_T/Q_T)$ has a finite limit
$\ln\ell_H$, say. Letting $S\to\infty$ and exponentiating yields
$p_R/Q_R=\ell_H(1+O(R^{-m}))$.

For $a=T^{-H}$ the denominator in \eqref{75} tends to $p_T>0$
by \eqref{81}, and \eqref{75} bounds $\rho^a_{b,S}(z)$ away from zero and hence  \eqref{75} extends to $S=\infty$ for this $a$. Moreover, for all  $T\ge R\ge1$
we obtain
\[
 \abs{\ln\rho^a_{b,\infty}(z)-\ln\rho^0_{b,T}(z)}
 \le 2C(1+z)R^{-m}
     +\abs{\ln\rho^a_{b,R}(z)-\ln\rho^0_{b,R}(z)} .
\]
For fixed $R$ the last term tends to zero as $T\to\infty$ by continuity
from above. Letting $R\to\infty$ and using $\rho^a_{b,S}(z)\le Ce^{Cz}$,
we conclude that $\rho^a_{b,\infty}(z)-\rho^0_{b,T}(z)\to0$.
Subtracting the two relations for $b=0,-1$ and using \eqref{81}
and $e^{2az}\to1$, we obtain
\[
 \frac{\Delta^0_T(z)}{Q_T}
 -\frac{e^{2az}\Delta^a_\infty(z)}{p_T}\longrightarrow0,
 \qquad T\to\infty .
\]

For finite $S$ and $z\ge1$ raise the standardised bounds for negative
times on finite grids by $u\ge0$. On $-j-1<\ln|t_i|\le-j$ they are
at least $ze^{Hj}+u$.
Integrating the logarithmic derivative in $u$ and passing to dense
grids, we obtain by \eqref{98}
\[
 0\le\frac{\Delta^a_S(z)}{P^a_{0,S}(z)}
 \le\ln\frac{P^a_{0,S}(z)}{P^a_{-1,S}(z)}
 \le C\sum_{j\ge0}\int_0^\infty e^{-c(ze^{Hj}+u)^2}\,du
 \le Ce^{-c'z^2}.
\]
For $0\le z<1$ we simply use $\Delta^a_S(z)\le P^a_{0,S}(z)$ and thus 
\[
 0\le e^{2az}\frac{\Delta^a_S(z)}{P^a_{1,S}(0)}
 \le C e^{(C+2)z-cz^2}, \quad 0\le a\le1, \quad z\ge0.
\]
For $0<a\le1$ the bound passes to $S=\infty$ by \eqref{81} and hence applying dominated convergence  
\begin{equation}\label{83}
 \frac1{Q_T}\int_0^\infty\Delta^0_T(z)\,dz
 -\frac1{p_T}\int_0^\infty e^{2az}\Delta^a_\infty(z)\,dz=o(1),
 \qquad a=T^{-H}.
\end{equation}
 
Note that 
both intervals $[-1,T]$ and $[0,T]$ contain zero. Integration of the tails, stationarity
of the increments and self-similarity imply
\[
 \int_0^\infty\Delta^0_T(z)\,dz
 =\E*{M_{[-1,T]}-M_{[0,T]}}
 =\big((T+1)^H-T^H\big)\E*{M_1}.
\]
Next, given   $a>0$ we set $d=(\sqrt2 a)^{1/H}$ and
$W(t)=\sqrt2 B(t)-|t|^{2H}$. It follows easily  applying the shift identity
of   \cite[Corollary~1]{DY}, see also \cite{HA} for extensions that   for   all $1\le S<\infty$
\[
 2a\int_0^\infty e^{2az}\Delta^a_S(z)\,dz
 =\E*{\sup_{-d\le t\le dS}e^{W(t)}-\sup_{0\le t\le dS}e^{W(t)}}
 =\mathcal H_{2H}(d(S+1))-\mathcal H_{2H}(dS).
\]
The integrand decreases with $S$ because  a violation on $[-1,0)$ is
required while the constraints on $[0,S]$ are retained. The limit
of the right-hand side therefore equals the limit of its arithmetic
means over $S=1,\ldots,n$, namely $d\mathcal H_{2H}$ by telescoping.
Applying dominated convergence, using the integrand at $S=1$ leads to  
\[
 \int_0^\infty e^{2az}\Delta^a_\infty(z)\,dz
 =\frac{d}{2a}\mathcal H_{2H}
 =2^{1/(2H)-1}T^{H-1}\mathcal H_{2H},\qquad a=T^{-H}.
\]
Multiplying \eqref{83} by $p_T T^{1-H}$, which tends to $C_H$ by
\cref{1}, and using $(T+1)^H-T^H\sim HT^{H-1}$, we obtain
\[
 H\E*{M_1}\ell_H=2^{1/(2H)-1}\mathcal H_{2H}
\]
establishing \eqref{58}. Since $C_H/\ell_H=C'_H$ the assertion for $Q_T$
follows from the estimate for $p_T/Q_T$ and \eqref{2} with $\tau=0$.
\end{proof}

\appendix
\section{Gaussian conditioning on lower orthants}\label{7}

Let $Z=(Z_1,\ldots,Z_n)^\top$ be a centred Gaussian vector with
nonsingular covariance matrix $\Sigma$ and density $\varphi$.
We understand vector inequalities coordinatewise.
For $v\in(-\infty,\infty]^n$ let $\mathcal I(v)=\{i:v_i<\infty\}$ and put
\[
 \mathcal L(v)=\ln\pk*{Z\le v},\qquad
 \Lambda(v)=\nabla\mathcal L(v),\qquad
 \mu(v)=\E*{Z\mid Z\le v},
\]
where we set $\Lambda_i(v)=0$ for $i\notin\mathcal I(v)$.
Gaussian decay allows us to differentiate
\[
 e^{\mathcal L(v+h)}=\int_{\{z\le v\}}\varphi(z+h)\,dz,\qquad h\in\R^n,
\]
under the integral at $h=0$. Since $\nabla\varphi(z)=-\Sigma^{-1}z\varphi(z)$
and $\mathcal L$ is nondecreasing in each coordinate, we obtain
\[
 \Lambda(v)=-\Sigma^{-1}\mu(v)\ge0.
\]
Note that for any centred random variable $Y$ jointly Gaussian with $Z$  
\begin{equation}\label{133}
 \E*{Y\mid Z\le v}=-\boldsymbol a^\top\Lambda(v),\qquad
 \boldsymbol a=\E*{YZ}.
\end{equation}

The following interpolation yields the estimates in \cref{112}
and the orthant comparison used in \cref{115}.

\begin{lemma}\label{89}
Let $u,v\in(-\infty,\infty]^n$ with $\mathcal I(u)=\mathcal I(v)=I$, 
let $A$ be a positive diagonal matrix such that
$q_A(z)=z^\top A\Sigma^{-1}z\ge0$ for all $z\in\R^n$ and set 
\[
 u_A=\mathsf D(u+Av),\qquad v_A=\mathsf D(v+Au), \quad  \mathsf D=(I_n+A)^{-1}
\]
with both bounds infinite outside $I$. Then
\begin{equation}\label{65}
 \mathcal L(u_A)+\mathcal L(v_A)-\mathcal L(u)-\mathcal L(v)
 \ge q_A\big(\mathsf D(\mu(u)-\mu(v))\big).
\end{equation}
In particular, we have 
\begin{equation}\label{91}
 q_A\big(\mu(u)-\mu(v)\big)
 \le \sum_{i\in I}A_{ii}(u_i-v_i)\big(\Lambda_i(v)-\Lambda_i(u)\big).
\end{equation}
\end{lemma}

\begin{proof}
We work on $(0,1)^n$ equipped with Lebesgue measure. Any lower triangular $C^1$ map $T$ on this cube with positive diagonal
derivatives is injective. By Jensen's inequality   we obtain   for  all $T\le b$ 
\[
 \E*{\ln\big(\varphi(T)J_T\big)}
 \le \ln\E*{\varphi(T)J_T}\le\mathcal L(b), \quad J_T=\det DT.
\] 
The expectation on
the left is well defined since $\ln^+ x\le x$ for $x>0$.

Let next $X,Y$ be the Knothe--Rosenblatt maps \cite{Knothe,Rosenblatt}
that push Lebesgue measure on the cube forward to the laws of $Z$
given $Z\le u$ and $Z\le v$, respectively and hence for $w\in(0,1)^n$ 
$X_i(w)$ is the $w_i$-quantile of $Z_i$ given $Z\le u$ and
$Z_j=X_j(w)$ for $j<i$, and similarly for $Y$.
In the interiors of the orthants the conditional distribution functions
are smooth by Gaussian decay and have positive densities.\\ 
Implicit differentiation shows that both maps are triangular and $C^1$,
with diagonal derivatives equal to the reciprocals of the successive
conditional densities. Multiplying gives
\[
 \varphi(X)J_X=e^{\mathcal L(u)},\qquad
 \varphi(Y)J_Y=e^{\mathcal L(v)}.
\]
 Both maps are triangular with positive diagonal derivatives and satisfy
$X_A\le u_A$, $Y_A\le v_A$, where $X_A=\mathsf D(X+AY), Y_A=\mathsf D(Y+AX)$. Applying the weighted arithmetic--geometric
mean inequality to each pair of diagonal derivatives yields 
$J_{X_A}J_{Y_A}\ge J_XJ_Y$.
Since  $X_A=Y+W$ and $Y_A=X-W$ with $W=\mathsf D(X-Y)$, then  
\[
 \ln\frac{\varphi(X_A)\varphi(Y_A)}{\varphi(X)\varphi(Y)}
 =(X-Y-W)^\top\Sigma^{-1}W=q_A(W)
\]
implying thus 
\[
 \begin{aligned}
 \mathcal L(u_A)+\mathcal L(v_A)
 &\ge \E*{\ln\big(\varphi(X_A)J_{X_A}\varphi(Y_A)J_{Y_A}\big)} \ge \mathcal L(u)+\mathcal L(v)+\E*{q_A(W)}.
 \end{aligned}
\]
Since $q_A$ is a nonnegative quadratic form, it is convex.
Hence $\E*{q_A(W)}\ge q_A(\E*{W})$, proving \eqref{65}.

Replace $A$ by $tA$ in \eqref{65}. At $t=0$ we have equality by
continuity and, for $i\in I$,
\[
 \left.\frac{d}{dt}(u_{tA})_i\right|_{t=0}
 =-\left.\frac{d}{dt}(v_{tA})_i\right|_{t=0}
 =A_{ii}(v_i-u_i).
\]
In view of the equality   $q_{tA}=tq_A$, the claim in \eqref{91} follows by taking right derivatives at zero.
\end{proof}

We note in passing that taking $A=I_n$ in \eqref{65} yields midpoint concavity of $\mathcal L$ and hence $\mathcal L$ is concave on $\R^n$ by continuity and for all
$u,v\in\R^n$
\begin{equation}\label{127}
 \mathcal L(u)-\mathcal L(v)\le (u-v)^\top\Lambda(v).
\end{equation}
\section*{Statement on the use of generative AI}

The initial ideas and calculations for this manuscript were
motivated by \cite{HashNovDebicki} submitted to Extremes in 2025 and recently to math arxiv. The authors made extensive
use of ChatGPT (OpenAI) in the mathematical development and
writing of the manuscript. Over several months, the authors,
with the assistance of ChatGPT, explored dozens of alternative
proof strategies, including the extension of the tangent process approach of
M\"onch to the case $H>1/2$ and an operator approach applicable to a wider class of processes. Among the numerous  viable alternatives developed and written up rigorously, the authors
selected a transparent probabilistic argument, which has been refined through numerous iterations.  

Claude (Anthropic) was also used to check mathematical arguments
in earlier versions of the manuscript.

The authors have carefully reviewed,  adjusted/developed,    edited the AI-generated
content of the manuscript and take full responsibility for all mathematical results,
proofs and the integrity of the final manuscript.

\end{document}